\documentclass[11pt]{amsart}
\usepackage[T1]{fontenc}
\usepackage{lmodern}
\usepackage{geometry}
\usepackage{mathrsfs}
\usepackage{bbm}
\usepackage{dsfont}
\usepackage{amsmath}
\usepackage{mathtools}
\usepackage{amsfonts}
\usepackage{amsthm}
\usepackage[english]{babel}
\usepackage{enumerate}
\usepackage{color}
\usepackage{theoremref}
\usepackage{enumitem}
\usepackage{ amssymb }
\usepackage{caption}
\usepackage[breaklinks]{hyperref}
\hypersetup{
	colorlinks = true, 
	linkcolor = blue, 
	citecolor = blue 
}

\usepackage{algorithm}
\usepackage{algpseudocode}
\usepackage{tikz}

\theoremstyle{definition}
\newtheorem{definition}{Definition}[section]

\newtheorem{remark}[definition]{Remark}

\theoremstyle{plain}
\newtheorem{theorem}[definition]{Theorem}

\newtheorem{lemma}[definition]{Lemma}

\def\R{\mathbb{R}}
\def\Z{\mathbb{Z}}

\def\se{\subseteq}

\DeclareMathOperator{\rank}{rank}

\renewcommand{\Pr}[1]{\mathbb{P}\left[#1\right]}

\definecolor{lblue}{rgb}{0.5,0.5,1}

\usepackage{definitions}

\title{On subgraph thresholds of random Cayley sum graphs}
\author{Felix Joos}
\author{John Larkin}
\author{Letícia Mattos}
\address{Institut für Informatik, Universität Heidelberg, Im Neuenheimer Feld 205, 69120 Heidelberg, Germany.}\email{\{joos, larkin, mattos\}@informatik.uni-heidelberg.de}
\begin{document}
\begin{abstract}
   For $n \geq 3$ prime and $S \subseteq \mathbb{Z}_n$, the Cayley sum graph $\Gamma_S$ has vertex set $\mathbb{Z}_n$, with two distinct vertices $x,y$ adjacent if and only if $x+y \in S$. 
   In 2005, Green asked the following question: to what extent does choosing a $p$-random subset $S \se \mathbb{Z}_n$ and forming $\Gamma_S$ simulate the selection of a binomial random graph on $n$ vertices? 
   Motivated by this problem, we show that in the random Cayley sum graph $\Gamma_p$, the thresholds for containing $K_k$ and $C_\ell$ coincide with those in $G_{n,p}$ for all $3 \le k = o(\log n)$ and $5 \le \ell \le n/15$.
   For cycles, this follows from a deterministic statement: if $n$ is sufficiently large, then $\Gamma_S$ contains $C_\ell$ for every such $\ell$ and every 4-set $S$.
   In contrast, and perhaps surprisingly, the thresholds differ for $K_{s,t}$ whenever $2 \le s \le t \le e^{O(s)}$ and $st =o(\log n)$. 
   Inspired by the work of Green, our main tool is a linear-algebraic method for counting sets and pairs of sets with small restricted sumsets, based on rank bounds for matrices which encode sumset collisions.
\end{abstract}

\maketitle

\vspace{-10pt}
\section{Introduction}
For $n \ge 3$ prime and $S \subseteq \Z_n$, the Cayley sum graph $\Gamma_S$ is the graph with vertex set $\Z_n$ and an edge between distinct $x,y \in \Z_n$ if and only if $x+y \in S$. 
If $S$ is formed by including each element of~$\Z_n$ independently with probability $p$, we call $\Gamma_p \coloneqq \Gamma_S$ the $p$-random Cayley sum graph. 
For every $s \in S$, the edges $xy$ with $x+y = s$ form an almost perfect matching. Consequently, there are strong dependencies in $\Gamma_p$, unlike in the binomial random graph $G_{n,p}$.

In 2005, Green~\cite{Green2005CountingSets} asked how closely $\Gamma_p$ resembles $G_{n,p}$.
The clique number was among the first parameters studied.
For $p=1/2$, Green's upper bound and a lower bound from the work of Alon~\cite{Alon2013ChromaticCayley} and Alon, Krivelevich and Sudakov~\cite{AlonKrivelevichSudakov1999ListColoring} show that the two clique numbers agree up to a constant factor with high probability.\footnote{All asymptotic statements in this paper are as $n \to \infty$ along the primes.}
In a recent breakthrough, Campos, Dahia and Marciano~\cite{CamposDahiaMarciano2024SparserCayley} showed that for $(\log n)^{-1/80} \le p \le 1/2$, the independence numbers of $\Gamma_p$ and $G_{n,p}$ agree asymptotically with high probability.
Nenadov~\cite{Nenadov2025SparseCayleySum} lowered the exponent to $-1/3+o(1)$, and Alon and Pham~\cite[Section~5]{AlonPham2025RandomCayley} announced a further improvement to $-2+o(1)$.
Further graph parameters such as the chromatic number \cite{Green2017} and the edge density of induced subgraphs~\cite{KonyaginShkredov2018Subgraphs} have also been investigated.

In this paper, we carry out a systematic study of subgraph thresholds\footnote{A graph property has threshold $p_0$ if its probability tends to $0$ for $p \ll p_0$ and to $1$ for $p \gg p_0$.} in $\Gamma_p$.
For fixed $k$-cliques, the following two bounds from earlier work leave a gap.
The counting result of Green and Morris~\cite[Proposition~6.1]{GreenMorris2016CountingSets} implies that $\Gamma_p$ is $K_k$-free with high probability when $p\ll n^{-4/k}$, whereas the second moment argument of Rué, Spiegel and Zumalacárregui~\cite{RueSpiegelZumalacarregui2018Thresholds} applied to the edge sums of $K_k$ gives $K_k\se\Gamma_p$ with high probability when $p\gg n^{-\frac{2}{k-1}}$.
Our first theorem closes this gap for fixed $k$ and also determines the threshold when $k$ grows with $n$.
Throughout the range $3\le k=o(\log n)$, we show that the threshold for $K_k \se \Gamma_p$ is the same as in $G_{n,p}$, see~\cite{Matula1976LargestClique}.
\begin{theorem}\label{thm:clique}
    If $3 \leq k = o(\log n)$, then $n^{-\frac{2}{k-1}}$ is the threshold for $K_k \se \Gamma_p$.
\end{theorem} 

Observe that $n^{-\frac{2}{k-1}}\ll p\le1$ implies $k=o(\log n)$. When $k=\Theta(\log n)$, the natural problem is to study the clique number of $\Gamma_p$ for fixed $p\in(0,1)$.

For $5\le\ell\le n/15$, the threshold for the appearance of $C_\ell$ in $\Gamma_p$ also agrees with that of~$G_{n,p}$~\cite{Bollobas1981Threshold,Luczak1991Cycles}.
The $0$-statement is immediate, since $S$ is empty with high probability when $p\ll n^{-1}$.
When $p\gg n^{-1}$, the $1$-statement follows from our deterministic theorem below.

\begin{theorem}\label{thm:cycle}
    Let $n$ be a sufficiently large prime.
    For every 3-set $S \se \mathbb{Z}_n$ and every $\ell \in [5,n/15]$ with $\ell \neq 8$, we have  $C_{\ell} \se \Gamma_S$.
    For every 4-set $T \se \mathbb{Z}_n$, we have $C_8 \se \Gamma_T$.
\end{theorem}

The theorem is best possible in the number of generators. 
For distinct $a,b\in\Z_n$, the graph~$\Gamma_{\{a,b\}}$ is connected, as it is possible to walk from any vertex $v$ to $v + a-b$ and $a-b$ generates $\Z_n$.
The vertices $2^{-1}a$ and $2^{-1}b$ have degree 1 while the others have degree 2, so~$\Gamma_{\{a,b\}}$ is a spanning path.
Moreover, three generators are not enough to guarantee an 8-cycle. 
For instance, one can check that $~\Gamma_{\{0,1,5\}}$ has no 8-cycle for every prime $n > 20$.

The thresholds for $K_{s,t}$ differ between $\Gamma_p$ and $G_{n,p}$ for a broad range of $s$ and $t$.
The threshold for $K_{s,t} \se G_{n,p}$ is $n^{-(s+t)/st}$ for $s = o(\log n)$ and $\log t=O(s)$, see~\cite{Bollobas1981Threshold}, while for $\Gamma_p$ we have the following result.

\begin{theorem}\label{thm:bipartite}
Let $1 \leq s \leq t$ with $s = o(\log n)$ and $ \log t = O(s)$. 
Then $n^{-(s+t-1)/st}$ is the threshold for $K_{s,t} \se \Gamma_p$.
\end{theorem}

To see why the thresholds differ, consider a copy of $K_{s,t}$ in $\Gamma_p$ with parts $A$ and $B$.
Translating the parts to $A+c$ and $B-c$ preserves all edge sums. 
At most $st=o(n)$ shifts make the parts intersect, so $\Theta(n)$ distinct copies appear together.
The bound on $s$ is also natural because~$n^{-(s+t-1)/st}$ tends to zero precisely when $s=o(\log n)$.
Some restriction on $t$ is necessary as well.
For example, we have $K_{1,t}\se\Gamma_S$ exactly when $|S|\ge t$, and hence the resulting threshold is $t/n$, which is of order $n^{-1}$ only for bounded $t$.

The near-regularity of $\Gamma_p$ suggests using the random $d$-regular graph as a benchmark, but its thresholds for fixed graphs containing a cycle have the same order as those in $G_{n,p}$ with~$p=d/n$~\cite{KimSudakovVu2007}. 
It is also worth mentioning that pseudorandomness gives upper bounds on subgraph thresholds in $\Gamma_p$. For fixed graphs, such bounds follow from the counting lemma of Conlon, Fox and Zhao~\cite{ConlonFoxZhao2014Pseudorandom}, though we expect sharper bounds in general.
For Hamilton cycles, the spectral estimates of Christofides and Markstr\"om~\cite{ChristofidesMarkstrom2012}, together with the Hamiltonicity theorem for expanders~\cite{DraganicEtAl2024}, imply that $\Gamma_p$ is Hamiltonian with high probability when $p\gg(\log n)/n$.

We outline the proof for cliques, since the argument for complete bipartite graphs is similar.
The $1$-statement follows from a standard application of the second moment method to the number of copies of $K_k$ with pairwise distinct edge sums.
The main difficulty of the paper is to estimate the expected number of $k$-cliques for the $0$-statement.
Following earlier work~\cite{Green2005CountingSets,GreenMorris2016CountingSets}, let $\Ss_{K_k}(m)$ denote the family of copies of $K_k$ on $\Z_n$ with $m$ distinct edge sums.
Each such copy contributes $p^m$ to the expectation, so we need upper bounds on $|\Ss_{K_k}(m)|$ sharp enough to offset the greater weight of copies with fewer distinct sums.

While Green~\cite{Green2005CountingSets} and later Green and Morris~\cite{GreenMorris2016CountingSets} used Freiman's lemma~\cite{TaoVu2006AdditiveCombinatorics} to bound $|\Ss_{K_k}(m)|$, we improve their bounds via a simple linear-algebraic argument with roots in the methods from \cite{Green2005CountingSets,KonyaginLev2000,RueSpiegelZumalacarregui2018Thresholds}.
For each $F\in\Ss_{K_k}(m)$, repeated edge sums give a system of linear equations among its vertices. 
We show that every such system contains at least some number $r=r(k,m)$ of equations that are linearly independent, and choose $r$ of them as the rows of a matrix.
For each ordering $\xb \in \Z_n^k$ of the vertices of $F$, writing the chosen relations in that coordinate order gives rise to a matrix $B$ of rank $r$ over $\R$ satisfying $B\xb\equiv0\pmod n$.
We then reduce the problem to counting vector-matrix pairs $(\xb,B)$ where $\xb \in \ker_{\Z_n}B$. 
A standard rank--nullity argument gives an upper bound on the number of pairs by estimating the size of the kernel of each $B$.
Besides this reduction step, our main contribution is a lower bound on the number of such matrices $B$ for each fixed $\xb$. 
This is done by building $B$ row by row, bounding at each step how many pairs of edges with the same sum give a row outside the span of those already~chosen.

The rest of our paper is organised as follows:
in Section~\ref{sec:0-statement}, we prove the 0-statements of Theorems~\ref{thm:clique} and~\ref{thm:bipartite}; in Section~\ref{sec:1-statement} we prove the corresponding 1-statements; and in Section~\ref{sec:cycles} we prove Theorem~\ref{thm:cycle}, our deterministic result on cycle containment.

\section{The 0-statement via counting subgraphs with few edge sums}\label{sec:0-statement}

In this section, we prove the 0-statements in Theorems~\ref{thm:clique} and~\ref{thm:bipartite}.
Throughout, $n$ is an odd prime.
For a graph $H$, we denote by $v_H$ and $e_H$ its number of vertices and edges, respectively.
Extending the notation for cliques from the introduction, we let $\mathcal{S}_H(m)$ be the collection of all copies $F$ of $H$ such that $V(F) \se \mathbb{Z}_n$ and $|\{x+y: xy \in E(F) \} | = m.$

Let $Z_H$ be the random variable that counts the number of copies of $H$ in $\Gamma_p$.
We have
\begin{align}
    \mathbb{E}[Z_H] = \sum \limits_{m} |\mathcal{S}_H(m)| \cdot p^m.  \label{expectation}
\end{align}
For cliques, we show that this expectation is $o(1)$ if $p = o(n^{-2/(k-1)})$, so the 0-statement follows from Markov's inequality. 
For complete bipartite graphs, we obtain the weaker bound $o(n)$ if~$p = o(n^{-(s+t-1)/st})$.
This still suffices since, when $st=o(n)$, the presence of a single copy of~$K_{s,t}$ in $\Gamma_p$ guarantees $\Omega(n)$ distinct copies with the same set of edge sums.

We give an elementary and uniform upper bound on $|\mathcal{S}_H(m)|$.
For cliques, our bound on~$|\mathcal{S}_{K_k}(m)|$ holds for all $k\ge3$
and $m\ge1$ and sharpens the estimate of Campos, Dahia and
Marciano~\cite[Proposition~8.6]{CamposDahiaMarciano2024SparserCayley},
who refined the argument of Green and Morris~\cite[Proposition~5.1]{GreenMorris2016CountingSets}.
For the edge colouring $xy\mapsto x+y\pmod n$, it also improves the dependence
on $n$ in the bound of Conlon, Fox, Pham and Yepremyan~\cite[Theorem~1.4]{conlon2024clique}
for the number of $k$-sets spanning at most $m$ colours in $K_n$.
Our bound on $|\mathcal{S}_{K_{s,t}}(m)|$ allows unequal part sizes and,
in the large sumset range, improves the corresponding estimate of Dahia,
Marciano and Souza~\cite[Corollary~4.3]{DahiaMarcianoSouza2026Dense}
for pairs of equal-sized sets $A,B\subseteq[n]$ with $|A+B|\le m$.

\begin{theorem}\label{thm:d_0_sumset_bound}
Let $n$ be an odd prime and $H$ a clique or complete bipartite graph with $v_H \ge 3$. Then for every $m$,
    \begin{align*}
        |\mathcal{S}_H(m)| \le \left ( \dfrac{2^{15}m}{v_H} \right )^{v_H} n^{\frac{v_H}{e_H}m}.
    \end{align*}
\end{theorem}

\begin{proof}[Proof of the 0-statements of Theorems~\ref{thm:clique} and~\ref{thm:bipartite}, assuming Theorem~\ref{thm:d_0_sumset_bound}]
Let $h=o(1)$ and~$H$ be a clique or a complete bipartite graph.
For $H=K_{1,1}$, the threshold is trivially $n^{-1}$, so we may assume that $v_H\ge 3$.
Set $\delta = \delta_H$ to be 1 when $H$ is a complete bipartite graph and 0 when~$H$ is a clique, and take $p = h \cdot n^{-\frac{v_H}{e_H}+\frac{\delta}{e_H}}.$
Whenever $\mathcal{S}_H(m)\ne\emptyset$, each edge-sum class is a matching,
so $m\ge\Delta(H)\ge v_H/2$. 
Moreover, since $\log x \leq x$ for all $x >0$, we have~$v_H\log(m/v_H)\le m$ and Theorem~\ref{thm:d_0_sumset_bound} gives $|\mathcal{S}_H(m)|\le e^{22m}n^{v_Hm/e_H}$. Hence,
\begin{align*}
    \mathbb{E}[Z_H]  
\leq\sum \limits_{m = v_H/2}^{e_H}(e^{22}h)^m n^{\frac{\delta m}{e_H}}
\le\frac{e^{22}h \cdot n^\delta}{1-e^{22}h}
=o(n^{\delta}).
\end{align*}
For cliques, $\delta=0$, so Markov's inequality gives the 0-statement.

When $H$ is a complete bipartite graph, we generate copies with the same edge sums by shifting its two parts in opposite directions. Let $F\in\mathcal{S}_H(m)$ have parts $A$ and $B$. Since
\[
(A+c)+(B-c)=A+B
\]
for every $c\in\mathbb Z_n$, the subsets $A+c$ and $B-c$ are the parts of a copy of $H$ with the same edge sums as $F$ whenever they are disjoint. These sets intersect precisely when $2c=b-a$ for some~$a\in A$ and $b\in B$, so at least $n-e_H$ values of $~c$ give disjoint parts.
Moreover, distinct values of $c$ give distinct ordered pairs of parts. Indeed, if $A+c=A+d$, then summing the elements of these sets in $\mathbb Z_n$ gives 
\[
\sum_{a\in A}a+|A|c=\sum_{a\in A}a+|A|d,
\]
and hence $|A|(c-d)=0$. Since $n$ is prime and $0<|A|<n$, we obtain $c=d$. Each unlabelled copy of $H$ arises from at most two such ordered pairs, with two possible only when the parts have equal size. Since all these copies have the same edge sums, they are present in $\Gamma_p$ whenever~$F$ is. Consequently, $Z_H>0$ implies that $Z_H \ge (n-e_H)/2$.
The hypotheses~$s=o(\log n)$ and~$\log t=O(s)$ imply $e_H=st=o(n)$. Hence, by Markov's inequality
\begin{equation*}
    \mathbb P[Z_H>0]
\leq\frac{2\mathbb E[Z_H]}{n-e_H}
=o(1).\qedhere
\end{equation*}
\end{proof}

Before turning to the proof of Theorem~\ref{thm:d_0_sumset_bound}, we briefly discuss the history of counting cliques with a prescribed number of distinct edge sums, a problem that goes back to Green~\cite{Green2005CountingSets}.
Much of the subsequent work was motivated by determining the clique and independence numbers of random Cayley sum graphs~\cite{CamposDahiaMarciano2024SparserCayley, GreenMorris2016CountingSets} and by the Alon--Balogh--Morris--Samotij conjecture~\cite{AlonBaloghMorrisSamotij2014Refinement}.
Roughly speaking, the latter states that if $k\gg\log n$ and $m\ll k^2$, then the number of~$k$-sets~$A\subseteq[n]$ with $|A+A|\le m$ is at most $2^{o(k)}\binom{m/2}{k}$.
The binomial coefficient comes from taking~$k$-subsets of a fixed arithmetic progression $P$ of length about $m/2$.
Green and Morris~\cite{GreenMorris2016CountingSets} proved the conjecture for $m/k = O(1)$, and the range was later extended to $m/k \ll k/(\log n)^3$ by Campos~\cite{Campos2020DoublingConstant} and to $m/k \ll k/(\log n)^2$ by Liu, Mattos and Szabó~\cite{LiuMattosSzabo2024SmallSumset}.
Refined counting and typical structure results are also known in some ranges, see~\cite{CamposCollaresMorrisMorrisonSouza2022TypicalStructure,CamposDahiaMarciano2026Dimension}.
For complete bipartite graphs with comparable part sizes, sharper counting estimates are also known~\cite{CamposCoulsonSerraWotzel2023,LiuMattosSzabo2024SmallSumset}.

For $k\ll\log n$, the counting problem behaves differently.
A construction of Morris, described in~\cite{Campos2020DoublingConstant,CamposDahiaMarciano2026Dimension}, shows that the conjectured bound can fail when $m/k\gg k/\log n$.
The construction takes most points from a short arithmetic progression and chooses the remaining $\Theta(m/k)$ points freely outside it.
The resulting sets still satisfy $|A+A|\le m$, while the freely chosen points contribute $n^{\Omega(m/k)}$ choices.
For $k\ll\log n$, these choices alone can exceed the conjectured bound.
Few estimates for $|\mathcal{S}_{K_k}(m)|$ cover this range, which is precisely the one needed for the 0-statement of Theorem~\ref{thm:clique}.

\subsection{A little linear algebra and proof overview}\label{subsec:little_linear_algebra}
We will follow the method of encoding additive identities by vectors developed by Konyagin and Lev~\cite{KonyaginLev2000}, in the same spirit as in~\cite{Green2005CountingSets}.
Let $H$ be a graph with vertex set $[v_H]$ and let $e_1,\dots,e_{v_H}\in\{0,1\}^{v_H}$ be the standard basis vectors.
For a partition $\Pi$ of $E(H)$ into matchings, define $V_{\Pi}$ to be the collection of vectors of the form
\begin{align}\label{eq:span-of-Vx}
    e_a + e_b - e_c - e_d \quad \text{ with } ab, cd \in C \text{ for some } C \in \Pi.
\end{align}

Let $\mathcal{O}_H(m)$ be the collection of vectors $\xb=(x_1,\ldots,x_{v_H}) \in \mathbb{Z}_n^{v_H}$ with pairwise distinct coordinates such that $|\{x_i + x_j: ij \in E(H)\}| = m$. Each copy of $H$ in $\mathcal{S}_H(m)$ corresponds to exactly $|\text{Aut}(H)|$ distinct tuples in $\mathcal{O}_H(m)$. Consequently,
\begin{align*}
    |\mathcal{O}_H(m)| = |\text{Aut}(H)| \cdot |\mathcal{S}_H(m)|.
\end{align*}
We can associate with each $\xb \in \mathcal{O}_H(m)$ a partition of $E(H)$ into $m$ matchings as follows.
For each $s \in \mathbb{Z}_n$, 
let $C_s = \big \{ij \in E(H): x_i + x_j = s \big \}$ and let $\Pi_{\xb}^H$ consist of all nonempty classes~$C_s$.
For simplicity, we write the collection of vectors arising from this partition as $V_{\xb}^H \coloneqq V_{\Pi_{\xb}^H}$. That is, for $x \in \Os_H(m)$, we include $e_a + e_b - e_c - e_d$ in $V_{\xb}^H$ whenever $ab,cd \in E(H)$ and~$x_a + x_b - x_c - x_d \equiv 0 \pmod n$. 
Consequently, $\xb$ is orthogonal to every vector in $V_{\xb}^H$ over~$\mathbb{Z}_n$ and $V_{\xb}^H$  records the collisions among the edge sums $x_i + x_j$ for $ij \in E(H)$. 
A first idea to bound~$|\mathcal{O}_H(m)|$ is by counting suitable matrices consisting of rows of the form $e_a + e_b - e_c - e_d$ and bounding the sizes of their kernels over $\mathbb{Z}_n$.
Throughout, for $m \in [e_H]$,~we~set
\begin{align*}
        r_0^H \coloneq \left \lceil \frac{v_H}{e_H} \left (e_H - m \right ) \right \rceil.
\end{align*}
The reader may think of $r_0^H$ as a measure of the number of
repetitions among the edge sums of~$H$. 
One of our main new ingredients is the next lemma, which shows that, when $H$ is a clique or a complete bipartite graph with $v_H\ge3$,
the set $V_{\xb}^H$ contains at least $r_0^H$ linearly independent vectors over $\mathbb{R}$. 
More generally, the same bound holds for $V_{\Pi}$ for every partition $\Pi$ of $E(H)$ into $m$ matchings.
It replaces Freiman's lemma, which earlier upper bounds on $|\mathcal{S}_{K_k}(m)|$ and related counts use to bound the Freiman dimension of a set in terms of the size of its sumset; see~\cite[Lemma~22]{Green2005CountingSets}, \cite[Proposition~3.4]{GreenMorris2016CountingSets} and~\cite[Lemma~2.2]{CamposDahiaMarciano2026Dimension}.
Perhaps this is the only step that uses the structure of $H$ in an essential way;
see Remark~\ref{rem:where-structure}.

\begin{lemma}\label{lemma:rank_bound}
    Let $m \ge 1$ and $H$ be a clique or a complete bipartite graph with $v_H \ge 3$.
    For every partition $\Pi$ of $E(H)$ into $m$ matchings, the collection $V_{\Pi}$ has at least $r_0^H$ linearly independent vectors over $\mathbb{R}$.
\end{lemma}

Bounding $|\mathcal{S}_H(m)|$ is closely related to bounding from below the dimension of the subspace spanned by $V_{\xb}^H$, and this is the main reason why Theorem~\ref{thm:d_0_sumset_bound} does not extend to all graphs.
The relations in $V_{\xb}^H$ can be too few, linearly dependent, or concentrated on a small set of vertices, so that their span has dimension less than $r_0^H$.

We will prove Lemma~\ref{lemma:rank_bound} in Section~\ref{sec:lemmas-proofs}.
The advantage of working over $\mathbb{R}$ is that we can compare Euclidean norms between vectors and use orthogonal projections.
Under the assumption that $v_H < \log_2 n$, we can easily show that Lemma~\ref{lemma:rank_bound} still holds when $\mathbb{R}$ is replaced by $\mathbb{Z}_n$.
In fact, let $B$ be a matrix whose rows are $r_0^H$ vectors from $V_{\Pi}$ which are linearly independent over $\mathbb{R}$.
If $r_0^H > 0$, then by Lemma~\ref{lemma:rank_bound} there exists an $r_0^H \times r_0^H$ submatrix $D$ of~$B$ with nonzero determinant.
As each row of $B$ has Euclidean norm $2$ and as $2^{r_0^H} \le 2^{v_H} < n$, Hadamard's inequality gives
\begin{align}\label{eq:bound-determinant}
    0<|\det D|\leq 2^{r_0^H}<n,
\end{align}
and hence $\det D \not \equiv 0 \pmod n$.
Recall that the rank of a matrix over any field equals the largest order of a submatrix with nonzero determinant. 
As $D$ is a submatrix of $B$ with nonzero determinant over $\Z_n$, it follows that $\rank_{\Z_n}(B) = r_0^H$.

Knowing that $V_{\xb}^H$ has at least $r_0^H$ linearly independent vectors over $\Z_n$ already gives a non-trivial bound on $|\mathcal{O}_H(m)|$.
Let $\mathcal{B}_{m}^H$ be the collection of all $r_0^H \times v_H$ matrices whose rows are linearly independent over $\mathbb{R}$ and belong to the same $V_{\xb}^H$, for some $\xb \in \mathcal{O}_H(m)$. 
When $r_0^H=0$, we use the convention that the matrix with no rows has rank zero and kernel $\mathbb Z_n^{v_H}$. 
Recall that~$\xb \in \Os_H(m)$ is orthogonal to all vectors in~$V_{\xb}^H$. Consequently,~$\xb \in \ker_{\Z_n}(B)$ for some~$B \in \Bs_{m}^H$~and
\begin{equation}\label{eq:inclusion_ordered_vectors}
    \Os_H(m) \subseteq \bigcup_{B \in \Bs_m^H} \ker_{\Z_n}(B).
\end{equation}
As each row of $B \in \Bs_{m}^H$ is of the form $e_a + e_b - e_c - e_d$ for $ab,cd \in E(H)$, it is determined by an ordered pair of edges. Hence, the number of such matrices is at most
\begin{align}\label{eq:size-of-Bk}
    |\mathcal{B}_{m}^H| \le e_H^{2r_0^H}.
\end{align}
Recall that if $v_H < \log_2 n$, then~\eqref{eq:bound-determinant} holds, and hence $\rank_{\Z_n}(B) = r_0^H$ for every $B \in \Bs_m^H$. 
By the rank-nullity theorem, $\ker_{\Z_n}(B)$ has dimension $v_H-r_0^H$.
Since every element of the kernel can be written uniquely as a linear
combination of the vectors in a fixed basis, with $n$ choices for each
coefficient, we have $|\ker_{\Z_n}(B)| = n^{v_H-r_0^H}$.
Therefore, \eqref{eq:inclusion_ordered_vectors} and~\eqref{eq:size-of-Bk} give
\begin{align*}
    |\mathcal{S}_H(m)| \le |\mathcal{O}_H(m)| \le e_H^{2r_0^H} n^{v_H-r_0^H} \le e_H^{2r_0^H} n^{\frac{v_H}{e_H}m}
\end{align*}
whenever $v_H < \log_2 n$. This already gives the required power of $n$ in this range, but the multiplicative factor still needs improvement.

The advantage of having a version of Lemma~\ref{lemma:rank_bound} over $\mathbb{Z}_n$ is that we can apply the rank--nullity theorem to bound the sizes of these kernels.
For larger values of $v_H$, however, the preceding argument no longer guarantees the rank bound over $\mathbb{Z}_n$.
Our next lemma allows us to bound the kernels directly from the rank over $\mathbb{R}$, at the cost of a factor of $2^{r_0^H}$.

\begin{lemma}\label{lemma:bound-ker}
    Let $1 \le r \le k$ and let $n$ be an odd prime. 
    If $B \in \mathbb{Z}^{r \times k}$ is a matrix with $\rank_{\mathbb{R}} (B) = r$ and all its rows have Euclidean norm at most 2, then
    \begin{align*}
        |\ker_{\Z_n}(B)| \le 2^r n^{k-r}.
    \end{align*}
\end{lemma}

We postpone the proof of this lemma to Section~\ref{sec:lemmas-proofs}.
It is worth mentioning that previous arguments avoid working in $\mathbb{Z}_n$ by moving to the integers, either by identifying $\mathbb{Z}_n$ with~$\{0,\dots,n-1\}$, which can double the size of the sumset~\cite[Lemma~22]{Green2005CountingSets}, or by first mapping the set into a short interval with a dilation~\cite[Lemmas~3.6 and~3.7]{GreenMorris2016CountingSets}.

Note that combining Lemma~\ref{lemma:bound-ker} with~\eqref{eq:size-of-Bk} gives the crude bound $|\mathcal{S}_H(m)|\le e_H^{2r_0^H}2^{r_0^H}n^{v_H-r_0^H}$. 
To improve it, we observe that each ordering $\xb \in \mathcal{O}_H(m)$ lies in the kernel of many matrices in $\mathcal{B}_m^H$.
We exploit this multiplicity through an elementary double-counting argument.
For~$\xb \in \mathcal{O}_H(m)$, define $N(\xb)$ to be the number of matrices $B \in \mathcal{B}_{m}^H$ such that $B\xb \equiv 0 \pmod n$.
Our next lemma, another new ingredient of our proof, gives a lower bound on $N(\xb)$ for every ordering~$\xb\in \mathcal{O}_H(m)$.
\begin{lemma}\label{lemma:bound-on-Nx}
    Let $n$ be an odd prime, $m \geq 1$ and let $H$ be a clique or a complete bipartite graph with $v_H \ge 3$ and $r_0^H\ge1$.
    For every $\xb\in \mathcal{O}_H(m)$ we have
    \begin{align*}
        N(\xb) \ge \left ( \dfrac{e_H^2(r_0^H)^2}{2^{7}v_H^2m} \right )^{r_0^H-1}.
    \end{align*}
\end{lemma}
We prove Lemma~\ref{lemma:bound-on-Nx} in Section~\ref{sec:lemmas-proofs}.
Now we are ready to prove Theorem~\ref{thm:d_0_sumset_bound}.
\begin{proof}[Proof of Theorem~\ref{thm:d_0_sumset_bound},
assuming Lemmas~\ref{lemma:rank_bound},~\ref{lemma:bound-ker} and
\ref{lemma:bound-on-Nx}]
To lighten notation, we write~$v = v_H$ and $r = r_0^H$.
We may assume that $\mathcal{S}_H(m)$ is non-empty.
If $r = 0$, then $m = e_H$, and hence the required bound trivially follows from $|\mathcal{S}_H(m)| \le |\mathcal{O}_H(m)| \le n^{v}.$
Thus, we may assume that $1 \leq r \leq v$. Our strategy is to count pairs $(\xb,B)$, where $\xb \in \mathcal{O}_H(m)$ and $B\in\mathcal{B}_{m}^H$ satisfies~$B\xb\equiv0\pmod n$. By Lemma~\ref{lemma:bound-on-Nx}, for each of the $|\Os_H(m)|$ choices of $\xb$ there are at least $( \frac{e_H^2r^2}{2^{7}v^2m})^{r-1} \geq e_H^{2r - 2} (\frac{r^2}{2^7v^2m})^r$ choices of $B$. By~\eqref{eq:size-of-Bk}, there are at most $e_H^{2r}$ choices of $B\in\mathcal{B}_{m}^H$ and, for each such $B$, Lemma~\ref{lemma:bound-ker} gives at most $2^r n^{v-r}$ vectors $\xb$ with $B \xb \equiv 0 \pmod n$. It follows that
\begin{equation*}
    |\Os_H(m)| \cdot e_H^{2r - 2} \left(\frac{r^2}{2^7v^2m}\right)^r \leq e_H^{2r} \cdot 2^r n^{v-r}.
\end{equation*}
Since $e_H \leq 2^v$, $r \leq v$ and $m \geq 1$, we obtain
\begin{equation*}
    |\Os_H(m)| \leq 2^{10v} m^v \left(\frac{v}{r}\right)^{2r} n^{v-r} \leq \left(2^{12}m\right)^v n^{v-r}.
\end{equation*}
In the last inequality, we used that $(v/r)^{2r} \leq 2^{2v}$. Indeed, since $\log_2 x \leq x$ for all $x > 0$, we have $r \log_2(v/r) \leq v$. Since $H$ is a clique or a complete bipartite graph, we have~$|\mathrm{Aut}(H)| \ge v! / 2^{v} \ge (v/8)^{v}$. It follows that
\begin{equation*}
    |\Ss_H(m)| = \frac{|\mathcal{O}_H(m)| }{|\mathrm{Aut}(H)| }\leq \left(\frac{2^{15}m}{v}\right)^v n^{v-r} \leq \left(\frac{2^{15}m}{v}\right)^v n^{\frac{v}{e_H}m}.
\end{equation*}
The final inequality follows from the definition of $r$, which gives $v-r \leq vm/e_H$.
\end{proof}

\subsection{Proofs of the auxiliary lemmas}\label{sec:lemmas-proofs}
In this section, we prove Lemmas \ref{lemma:rank_bound}, \ref{lemma:bound-ker} and \ref{lemma:bound-on-Nx}.

We begin by outlining the proof of Lemma~\ref{lemma:rank_bound} when $H$ is a clique.
The argument for complete bipartite graphs is similar, but requires a suitable
normalisation to account for the different vertex degrees.
Let $U=\operatorname{span}_{\mathbb R} V_{\Pi}$ and set $z_{ij}=e_i+e_j$
for each $ij\in E(H)$.
For a subspace $W$, write $P_W$ for the orthogonal projection onto $W$.

Observe that projecting the vectors $z_{ij}$ onto $U^\perp$ identifies all
edges in the same class of $\Pi$.
Indeed, if $ij,ab\in C$ for some $C\in\Pi$, then $z_{ij}-z_{ab}\in U$,
and hence $P_{U^\perp}(z_{ij})=P_{U^\perp}(z_{ab})$ by linearity.
Now consider a class $C\in\Pi$ of size $t$.
Since the projected vectors coincide and orthogonal projections cannot increase
lengths, for every $ij \in C$ we have
\begin{align*}
   t\| P_{U^{\perp}}(z_{ij})\|_2 = \left\|\sum_{ab \in C} P_{U^{\perp}}(z_{ab})\right\|_2 = \left\|P_{U^{\perp}}\left(\sum_{ab \in C} z_{ab} \right)\right\|_2 \leq \left\|\sum_{ab \in C} z_{ab}\right\|_2 = \sqrt{2t}.
\end{align*}
The last equality follows as $C$ is a matching. This implies that~$\sum_{ij \in C} \|P_{U^{\perp}}( z_{ij})\|_2^2 \le 2.$
That is, projecting onto $U^\perp$ reduces the total mass of the vectors in $C$, measured by the sum of their squared norms, from $2t$ to at most $2$.
Consequently, by Pythagoras, the projection onto~$U$ retains all but at most $2$ units of this mass.
On the other hand, projecting the edge vectors onto a uniformly random one-dimensional subspace of $\mathbb R^{v_H}$ retains, on average, a fraction $1/v_H$ of their total mass $\sum_{ij\in E(H)}\|z_{ij}\|_2^2=2e_H$.
The key observation is that projecting onto any one-dimensional subspace of $U$ retains at most this fraction.

\begin{proof}[Proof of Lemma~\ref{lemma:rank_bound}]
The case $r_0^H=0$ is immediate, so assume that $r_0^H\geq1$.
Let $D \in \mathbb{R}^{v_H \times v_H}$ be the diagonal matrix with
\begin{align*}
    D_{ii} \coloneqq \sqrt{\dfrac{e_H}{v_H d_i}},
\end{align*}
where $d_i$ denotes the degree of vertex $i$ in $H$.
For each $ij \in E(H)$, define $\wb_{ij} = D(e_i + e_j)$ and let $W$ be the span over $\mathbb{R}$ of the differences $\wb_{ab} - \wb_{cd}$ with $ab, cd$ in the same class of $\Pi$.
Since~$D$ is invertible, the subspaces $W$ and $\text{span } V_{\Pi}$ have the same dimension over $\mathbb{R}$, and hence it suffices to show that $\text{dim}_{\mathbb{R}} W \ge r_0^H$.

Note that, by the choice of $D$, every edge $ij\in E(H)$ satisfies
\begin{align}\label{eq:normalisation}
    \langle \wb_{ij}, D\mathbf{1}\rangle = \|\wb_{ij}\|_2^2 = D_{ii}^2+D_{jj}^2 = \frac{e_H}{v_H}\left(\frac{1}{d_i}+\frac{1}{d_j}\right) = 1.
\end{align}
Indeed, if $H=K_k$, then $d_i=d_j=k-1$ and $e_H/v_H=(k-1)/2$, and if $H=K_{s,t}$, then~$\{d_i,d_j\}=\{s,t\}$ and $e_H/v_H=st/(s+t)$.
In particular, $\langle \wb_{ab}-\wb_{cd}, D\mathbf{1}\rangle=0$ for all $ab,cd\in E(H)$, so $D\mathbf{1}$ is orthogonal to $W$.

Let $r \coloneqq \text{dim}_{\mathbb{R}} W$ and let $\ub^{(1)},\ldots,\ub^{(r)}$ be an orthonormal basis of $W$.
For $ij \in E(H)$, let $\yb_{ij}$ be the orthogonal projection of $\wb_{ij}$ onto $W$. We first bound
\begin{align*}
    T \coloneqq \sum \limits_{e \in E(H)} \| \yb_e \|_2^2 = \sum \limits_{\ell=1}^{r} \sum \limits_{e \in E(H)} \langle  \wb_{e}, \ub^{(\ell)} \rangle^2
\end{align*}
from above in terms of $r$.
Heuristically, we claim that each $\ub^{(\ell)}$ should contribute about $e_H/v_H$ to $T$.
Indeed, the choice of $D$ is motivated by the fact that, for every
$\ell \in [v_H]$, we have
\begin{align*}
     \sum \limits_{ij \in E(H)} \langle  \wb_{ij}, e_{\ell} \rangle^2 = \sum \limits_{ij \in E(H)} D_{\ell \ell}^2 \mathds{1}_{\{\ell \,\in\, \{i,j\}\}} = \dfrac{e_H}{v_H}.
\end{align*}
On average, one may expect that the same holds when $e_{\ell}$ is replaced by an arbitrary unit vector.
The obvious exception is the direction $D\mathbf{1}$, which has inner product $1$ with every $\wb_e$, but it is orthogonal to $W$.
We now show that, in fact, $T\le re_H/v_H$.

Fix $\ub\in W$ with $\|\ub\|_2=1$, and write $a_i\coloneqq D_{ii}u_i$ for $i\in[v_H]$.
Since $D\mathbf{1}\perp W$, we have~$\sum_{i \in [v_H]}a_i=\langle D\mathbf{1},\ub\rangle=0$.
As $\langle\wb_{ij},\ub\rangle=D_{ii}u_i+D_{jj}u_j=a_i+a_j$, expanding the squares gives
\begin{align*}
    \sum_{ij\in E(H)}\langle\wb_{ij},\ub\rangle^2=\sum_{ij\in E(H)}(a_i+a_j)^2=\sum_{i\in[v_H]}d_ia_i^2+2\sum_{ij\in E(H)}a_ia_j.
\end{align*}
The last sum is non-positive since $\sum_i a_i=0$.
Indeed, if $H$ is a clique, then
\begin{align*}
    2\sum_{ij\in E(H)}a_ia_j=\Bigl(\sum_{i \in [v_H]}a_i\Bigr)^2-\sum_{i\in[v_H]}a_i^2=-\sum_{i \in [v_H]}a_i^2,
\end{align*}
and if $H$ is complete bipartite with parts $V_1$ and $V_2$, then
\begin{align*}
    2\sum_{ij\in E(H)}a_ia_j=2\Bigl(\sum_{i\in V_1}a_i\Bigr)\Bigl(\sum_{j\in V_2}a_j\Bigr)=-2\Bigl(\sum_{i\in V_1}a_i\Bigr)^2,
\end{align*}
where we used $\sum_{i \in V_1} a_i + \sum_{j \in V_2} a_j = \langle D\mathbf{1},\ub\rangle = 0$. Therefore, as $d_iD_{ii}^2=e_H/v_H$ for every $i$,
\begin{align}\label{eq:sumdiui}
    \sum_{ij\in E(H)}\langle\wb_{ij},\ub\rangle^2\le\sum_{i\in[v_H]}d_iD_{ii}^2u_i^2=\frac{e_H}{v_H}\sum_{i\in[v_H]}u_i^2=\frac{e_H}{v_H}.
\end{align}
Applying~\eqref{eq:sumdiui} to each $\ub^{(\ell)}$ in the definition of $T$ gives 
\begin{equation}\label{equation:T_upper_bound}
   T\le re_H/v_H .
\end{equation}

We now bound $T$ from below, considering the edges within each class separately and then summing over all classes. 
For $C\in\Pi$ and distinct $e,f\in C$, the difference $\wb_e-\wb_f$ belongs
to~$W$, so its orthogonal projection onto $W$ is $\wb_e - \wb_f$, and hence $\yb_e-\yb_f=\wb_e-\wb_f$.
Since~$C$ is a matching, the vectors $\wb_e$ and $\wb_f$ have disjoint support, and therefore are orthogonal. Moreover,~$\|\wb_{ij}\|_2^2 =D_{ii}^2+D_{jj}^2 =1$ for all $ij \in E(H)$.
Consequently,
\begin{align*}
    \|\yb_e-\yb_f\|_2^2
    =\|\wb_e-\wb_f\|_2^2
    =\|\wb_e\|_2^2+\|\wb_f\|_2^2
    =2,
\end{align*}
which implies that
\begin{align*}
    2\binom{|C|}{2} & = \sum_{\{e,f\}\in\binom{C}{2}}\|\yb_e-\yb_f\|_2^2 = \sum_{\{e,f\}\in\binom{C}{2}} (\|\yb_e\|_2^2 + \|\yb_f\|_2^2 - 2 \langle \yb_e,\yb_f \rangle)\\
    & = |C| \sum_{e\in C}\|\yb_e\|_2^2
      -\left\|\sum_{e\in C}\yb_e\right\|_2^2 \le |C| \sum_{e\in C}\|\yb_e\|_2^2.
\end{align*}
Therefore,
$\sum_{e\in C}\|\yb_e\|_2^2\ge |C|-1$.
Summing over all classes and using \eqref{equation:T_upper_bound},
we obtain
\[
    e_H-m
    =\sum_{C\in\Pi}(|C|-1)
    \le T
    \le\frac{e_H}{v_H}r.
\]
Since $r$ is an integer, this gives the desired bound. 
\end{proof}

\begin{remark}\label{rem:where-structure}
The proof of Lemma~\ref{lemma:rank_bound} uses that $H$ is a clique or a complete bipartite graph in two places.
First, the normalisation $\|\wb_{ij}\|_2^2=\langle \wb_{ij},D\mathbf{1}\rangle=1$ needs $\frac1{d_i}+\frac1{d_j}=\frac{v_H}{e_H}$ for every edge $ij$, which holds for regular graphs and for biregular bipartite graphs.
Second, we use this hypothesis to prove~\eqref{eq:sumdiui}.
Elsewhere, the lower bound on $|\mathrm{Aut}(H)|$ supplies the factor $v_H^{-v_H}$ in the prefactor of
Theorem~\ref{thm:d_0_sumset_bound}; the 0-statement uses $\Delta(H)\ge v_H/2$ to absorb the prefactor~$(2^{15}m/v_H)^{v_H}$ into~$e^{22m}$, and in the bipartite 0-statement completeness is only used to bound the number of bad shifts by $e_H$.
\end{remark}
\begin{proof}[Proof of Lemma~\ref{lemma:bound-ker}]
Set $s\coloneqq\rank_{\mathbb Z_n}(B)$.
By the rank--nullity theorem, $|\ker_{\Z_n}(B)|=n^{k-s}$.
As~$\rank_{\mathbb R}(B)=r$, there is an $r\times r$ submatrix $D$ of $B$ with nonzero integer determinant.

By Gaussian elimination over $\mathbb Z_n$, there is an invertible $r\times r$ matrix $U$ over $\mathbb Z_n$ such that the last $r-s$ rows of $UB$ are zero.
Choose integer representatives for the entries of $U$, and denote the resulting integer matrix by $U$ as well.
We then have $n\nmid\det U$, and every entry in the last~$r-s$ rows of the integer matrix $UD$ is divisible by $n$.
Factoring $n$ from each of these rows shows that
\begin{align*}
    n^{r-s}\mid\det(UD)=\det U\det D.
\end{align*}
Since $n$ is prime and $n\nmid\det U$, it follows that $n^{r-s}\mid\det D$.
As all rows of $B$ have Euclidean norm at most 2, Hadamard's inequality therefore gives
\begin{align*}
    |\ker_{\mathbb{Z}_n}(B)|
    =n^{k-r}n^{r-s}
    \leq n^{k-r}|\det D|
    \leq2^r n^{k-r}.
\end{align*}
This concludes our proof. 
\end{proof}

\begin{proof}[Proof of Lemma~\ref{lemma:bound-on-Nx}]
We construct matrices $B$ with $r_0^H$ linearly independent rows over $\mathbb{R}$ from $V_{\xb}^H$, one row at a time.
At each stage $j=0,\ldots,r_0^H-1$, we bound from below the number of vectors in $V_{\xb}^H$ outside the span of the rows already selected.

Suppose that $j < r_0^H$ independent rows over $\mathbb{R}$ have already been chosen, forming $B_j$.
Define a partition $\Pi_j$ of $E(H)$ by putting $ab$ and $cd$ in the same class exactly when both
\begin{align}\label{eq:rowspanBj}
    ab,cd\in C\text{ for some }C \in \Pi_{\xb}^H
    \qquad \text{and} \qquad
    e_a+e_b-e_c-e_d
    \in \text{rowspan}_{\mathbb R}(B_j).
\end{align}
That is, $\Pi_j$ actually \emph{refines} the colour partition $\Pi_{\xb}^H$.

For each $C \in \Pi_{\xb}^H$, let $t_C$ be the number of $\Pi_j$-classes contained in $C$.
Fix an ordering $\preccurlyeq$ of~$E(H)$ and choose one representative edge from each of these $t_C$ pieces.
For each pair of distinct representatives $ab \preccurlyeq cd$, the vector $e_a + e_b - e_c - e_d$ is not in the row space over $\mathbb{R}$ of~$B_j$, since otherwise they would already belong to the same $\Pi_j$-class.
Therefore, appending this vector to $B_j$ increases the rank by $1$.
It follows that the number of choices for the next row is at least
\begin{align*}
    \sum \limits_{C \in \Pi_{\xb}^H} \binom{t_C}{2} 
    = \dfrac{1}{2}\sum \limits_{C \in \Pi_{\xb}^H} t_C^2 - \dfrac{1}{2}\sum \limits_{C \in \Pi_{\xb}^H} t_C 
    \ge \dfrac{m}{2} \left ( \dfrac{1}{m} \sum \limits_{C \in \Pi_{\xb}^H} t_C \right )^2 - \dfrac{1}{2}\sum \limits_{C \in \Pi_{\xb}^H} t_C 
    = \dfrac{|\Pi_j|^2}{2m} - \dfrac{|\Pi_j|}{2}.
\end{align*}
Above, we used convexity, that $|\Pi_{\xb}^H| = m$ and that $\sum \limits_{C \in \Pi_{\xb}^H} t_C = |\Pi_j|$.
As $|\Pi_j| \ge |\Pi_j| - m \geq 0$, it follows from above that the number of choices for the next row is at least
\begin{align}\label{eq:lower-bound-appending}
    \dfrac{|\Pi_j|}{2m} \cdot (|\Pi_j|-m) \ge \dfrac{(|\Pi_j|-m)^2}{2m}.
\end{align}

Now, it remains to bound $|\Pi_j|$ from below.  
By Lemma~\ref{lemma:rank_bound} we have
\begin{align*}
     \frac{v_H}{e_H} \left (e_H - |\Pi_j| \right ) \le \rank_{\mathbb{R}}(B_j) \le j
\end{align*}
for all $j \le r_0^H -1$.
Rearranging, we obtain
\begin{align}\label{eq:lower-bound-pi-j}
    |\Pi_j| - m \ge e_H - \dfrac{je_H}{v_H} - m.
\end{align}
On the other hand, by the definition of $r_0^H$,
\begin{align*}
    r_0^H-1 < \frac{v_H}{e_H}\left(e_H-m\right) \iff e_H - m>\frac{(r_0^H-1)e_H}{v_H}.
\end{align*}
Combining this estimate with~\eqref{eq:lower-bound-pi-j}, we obtain
\begin{align*}
    |\Pi_j|-m > \frac{e_H}{v_H} \cdot (r_0^H-1-j)
\end{align*}
for all $j \le r_0^H -1$.

At the final step, Lemma~\ref{lemma:rank_bound} guarantees at least one vector in $V_{\xb}^H$ outside the span of the selected rows.
Multiplying these bounds over all steps $j \le r_0^H -2$ gives
\begin{align*}
    N(\xb) \ge 
    \left ( \dfrac{e_H^2}{2v_H^2m} \right )^{r_0^H-1} \prod \limits_{j=0}^{r_0^H-2} (r_0^H-1-j)^2 
    = \left ( \dfrac{e_H^2}{2v_H^2m} \right )^{r_0^H-1} \cdot (r_0^H-1)!^2 \ge \left ( \dfrac{e_H^2(r_0^H)^2}{2^{7}v_H^2m} \right )^{r_0^H-1}.
\end{align*}
Above, we used that $(r_0^H-1)! \ge (r_0^H/8)^{r_0^H-1}$.
\end{proof}

\section{The 1-statement for cliques and complete bipartite graphs}\label{sec:1-statement}

Let $H$ be a clique or a complete bipartite graph with vertex set $[v_H]$, where $v_H \ge 2$.
Let $\mathcal{X}_H$ be the set of all vectors $\xb \in \mathbb{Z}_n^{v_H}$ with distinct coordinates such that the~set
\begin{align*}
    \Sigma_H(\xb) \coloneqq \big \{x_i+x_j: ij \in E(H) \big \}
\end{align*}
has size exactly $e_H$. 
The reader may think of $\xb \in \mathcal{X}_H$ as a particular labelled embedding of~$H$ in $\Gamma_{\Z_n}$ whose edge labels $x_i + x_j$ are all distinct.
Let $X_H$ count the vectors $\xb \in \mathcal{X}_H$ such that~$x_ix_j \in \Gamma_p$ for all $ij \in E(H)$. 

In this section, we prove the 1-statements of Theorems~\ref{thm:clique} and~\ref{thm:bipartite} by showing that, under their respective hypotheses, $X_H \ge 1$ with high probability when $p\gg n^{-(v_H-\delta_H)/e_H}$, where~$\delta_H=1$ if $H$ is bipartite (including $H=K_2$) and $\delta_H=0$ otherwise.

For a vector $\xb \in \mathcal{X}_H$ and a spanning subgraph $J \se H$, define $\mathcal{L}_H^J(\xb)$ to be the collection of all $\yb \in \mathcal{X}_H$ such that
\begin{align*}
    \Sigma_H(\xb) \cap \Sigma_H(\yb) = \big \{ y_i + y_j: ij \in E(J) \big \},
\end{align*}
that is, $\mathcal{L}_H^J(\xb)$ is the set of all labelled embeddings $\yb$ of $H$ in $\Gamma_{\Z_n}$ that contain edge labels from $\Sigma_H(\xb)$ exactly on the edges of $J$. Since the edge sums of $\yb$ are all distinct, every $\yb \in \Xs_H$ determines a unique spanning subgraph $J \subseteq H$ by the edge labels shared with $\Sigma_H(\xb)$.
By the second moment method, we have
\begin{align}\label{eq:2nd-moment}
    \Pr{X_H  = 0} \le \dfrac{\mathbb{V}ar X_H }{\mathbb{E}[X_H]^2} 
    \le \dfrac{1}{\mathbb{E}[X_H]^2} \sum \limits_{\xb \in \mathcal{X}_H}\sum \limits_{\substack{J \se H: \\ e_J \ge 1}} | \mathcal{L}_H^J(\xb) | p^{2e_H-e_J}.
\end{align}
As in the previous section, we obtain an upper bound on $|\mathcal{L}_H^J(\xb)|$ by estimating the rank of a matrix from below.
For $J \se H$, let $M_J$ be the $(e_J \times v_H)$-matrix whose row indexed by~$ij \in E(J)$ is given by $e_i + e_j$, where $e_1,\dots,e_{v_H}$ denote the standard basis in $\R^{v_H}$. Observe that if $\yb \in \mathcal{L}_H^J(\xb)$, then each entry of $M_J \yb$ belongs to $\Sigma_H(\xb)$.
Let $r_J = \rank_{\Z_n}(M_J)$ and let~$M'_J$ be a $(r_J \times v_H)$-matrix formed by choosing $r_J$ linearly independent rows from $M_J$.
It follows that
\begin{align}\label{eq:bound-on-L}
    | \mathcal{L}_H^J(\xb) | \le \big | \big \{ \yb \in \mathcal{X}_H: M_J' \yb \in \Sigma_H(\xb)^{r_J} \big \} \big | \le e_H^{r_J} n^{v_H - r_J}.
\end{align}
Indeed, there are $e_H^{r_J}$ vectors $\mathbf{b} \in \Sigma_H(\xb)^{r_J}$, and for each one, rank-nullity gives exactly $n^{v_H-r_J}$ solutions to $M'_J\yb=\mathbf{b}$ in $\Z_n^{v_H}$.
Our next lemma gives a lower bound on $r_J$ for every $J \se H$.

\begin{lemma}\label{lemma:rank-1-statement}
    Let $H$ be a clique or a complete bipartite graph and let $J \se H$. Then
    \begin{align*}
        r_J \ge e_J \cdot \dfrac{v_H -\delta_H}{e_H}.
    \end{align*}
\end{lemma}
\begin{proof}
    First, we claim that $\ker_{\Z_n}(M_H)$ has dimension $\delta_H$, and hence $r_H = v_H-\delta_H$ by the rank-nullity theorem.
    Indeed, every $\xb \in \ker_{\Z_n}(M_H)$ satisfies $x_i+x_j \equiv 0 \pmod n$ for all $ij \in E(H)$.
    If $H = K_t$ with $t \ge 3$, then for all distinct $i,j,k \in [v_H]$, we have
    \begin{align*} 
        2x_i \equiv (x_i + x_j) - (x_j + x_k) + (x_k + x_i) \equiv 0 \pmod n.
    \end{align*}
    As $n$ is an odd prime, 2 is invertible in $\Z_n$, and hence $x_i \equiv 0 \pmod n$ for all $i \in [v_H]$. 
    Therefore,~$\ker_{\Z_n}(M_H)$ contains only the zero vector.
    If $H$ is a complete bipartite graph with parts $A$ and $B$, 
    the edge equations $x_i \equiv -x_j \pmod n$ for $i\in A$ and $j\in B$ imply that $\xb$ is constant on each part, with opposite values on the two parts. Conversely, every such vector lies in the kernel, and hence $\ker_{\Z_n}(M_H)$ has dimension $1$.
   
    Let $R \subseteq E(H)$ be such that the vectors $\{ e_i + e_j: ij \in R \}$ form a basis of the row space of~$M_H$.
    In particular, $|R| = v_H - \delta_H$.
    For example, when $H$ is a complete bipartite graph,~$R$ could be the edges of any spanning tree; and when~$H$ is a clique on at least three vertices,~$R$ could be the edges of a spanning star plus an extra edge.
    Now let $\sigma: V(H) \to V(H)$ be a uniformly random automorphism\footnote{We have $ij \in E(H)$ if and only if $\sigma(i)\sigma(j) \in E(H)$.} of $H$.
    As all rows undergo the same permutation of coordinates, the vectors~$\{ e_{\sigma(i)} + e_{\sigma(j)}: ij \in R \}$ also form a basis of the row space of $M_H$. Write~$\sigma(R)=\{\sigma(i)\sigma(j):ij\in R\}$. Then
    \begin{align*}
        r_J \ge \mathbb{E} |E(J) \cap \sigma(R)| = \sum \limits_{e \in E(J)} \Pr{e \in \sigma(R)} = \sum \limits_{e \in E(J)} \Pr{\sigma(e) \in R}.
    \end{align*}
    In the last equality, we used that $e \in \sigma(R)$ if and only if $\sigma^{-1}(e) \in R$ and that $\sigma^{-1}$ is a uniformly random automorphism.

    For all $e,f \in E(H)$, we claim that $\Pr{\sigma(e) = f} = 1/e_H$.
    Indeed, as $H$ is edge-transitive, meaning that for every $g \in E(H)$, there exists an automorphism $\tau$ such that $\tau(f)=g$, the bijection $\sigma \mapsto \tau \circ \sigma$ pairs automorphisms sending $e$ to $f$ with those sending $e$ to $g$.
    Thus, all possible images of $e$ are equally likely.
    We conclude that 
    \begin{align*}
        r_J \ge \sum \limits_{e \in E(J)} \Pr{\sigma(e) \in R} = e_J \cdot \dfrac{|R|}{e_H} = e_J \cdot \dfrac{v_H - \delta_H}{e_H},
    \end{align*}
    as required.
\end{proof}

We are now ready to prove the $1$-statement for cliques and complete bipartite graphs.
\begin{proof}[Proof of the 1-statements of Theorems~\ref{thm:clique} and~\ref{thm:bipartite}]
    Set $\rho=e_H/(v_H-\delta_H)$ and write $p=f n^{-1/\rho}$, where $f \gg 1$. For each $r \ge 1$, we first bound the number of spanning subgraphs $J\se H$ with~$\rank_{\Z_n} M_J = r$.
    Let $\Bs_r$ be the collection of spanning subgraphs $R \subseteq H$ with exactly $r$ edges and whose corresponding $r$ vectors $\{e_i + e_j : ij \in E(R)\}$ are linearly independent over $\Z_n$. 
    For each $R \in \mathcal{B}_r$, let $F_R$ be the spanning subgraph of $H$ given by those edges $ij$ for which $e_i + e_j$ is in the span of $\{ e_i + e_j : ij \in E(R) \}$.
    Observe that for every $J \subseteq H$ with $r_J \coloneqq \rank_{\Z_n}M_J = r$, there exists some $R \in \Bs_r$ such that $R \subseteq J$, and hence $R \subseteq J \subseteq F_R$. 
    We may therefore count such graphs $J$ by first choosing $R \in \Bs_r$ in at most $\binom{e_H}{r}$ ways and then selecting a subgraph of~$F_R$ in at most $2^{e_{F_R}}$ ways.
    Since $\rank_{\Z_n} M_{F_R} = r$ by construction,
    Lemma~\ref{lemma:rank-1-statement} gives $e_{F_R} \le \rho r$, and hence
    \begin{align*}
        \bigl|\{J \subseteq H : V(J)=V(H) \text{ and } r_J = r\}\bigr|
    \le \sum \limits_{R \in \mathcal{B}_r} 2^{e_{F_R}} \le \binom{e_H}{r} \cdot 2^{\rho r}.
    \end{align*}
    Combining this count with~\eqref{eq:bound-on-L}, we obtain, for every $\xb \in \mathcal{X}_H$,
    \begin{align*}
        \sum \limits_{\substack{J \se H: \\ e_J \ge 1}} | \mathcal{L}_H^J(\xb) | p^{-e_J} \le \sum \limits_{r = 1}^{e_H} \sum \limits_{\substack{J \se H: \\ r_J = r}}  e_H^{r} n^{v_H - r} p^{-e_J} \le
        n^{v_H}\sum \limits_{r = 1}^{e_H} \sum \limits_{\substack{J \se H: \\ r_J = r}} \left ( \dfrac{e_H}{np^{\rho}} \right )^r \le 
        n^{v_H}\sum \limits_{r = 1}^{e_H} \left ( \dfrac{2^{\rho}e_H^2}{np^{\rho}} \right )^r.
    \end{align*}
    In the second inequality, we used that $e_J \le \rho r_J$, and hence $p^{-e_J} \le p^{-\rho r_J}$.

    Now note that $|\mathcal{X}_H|=(1-o(1))n^{v_H}$.
    Indeed, a tuple $\xb \notin \mathcal{X}_H$ satisfies $x_i=x_j$ for distinct indices $i,j$, or $x_i+x_j=x_a+x_b$ for distinct edges $ij,ab$. 
    There are at most $v_H^2+e_H^2=o(n)$ such equations, each with $n^{v_H-1}$ solutions in $\Z_n^{v_H}$.
   Replacing these bounds and $\mathbb{E}[X_H] = |\mathcal{X}_H|p^{e_H}$ into~\eqref{eq:2nd-moment}, we obtain
    \begin{align*}
        \Pr{X_H = 0} \le \dfrac{n^{v_H}}{|\mathcal{X}_H|}\sum \limits_{r = 1}^{e_H} \left ( \dfrac{2^{\rho}e_H^2}{np^{\rho}} \right )^r.
    \end{align*}

    The last expression tends to zero as long as $e_H^2 \ll n(p/2)^{\rho} = (f/2)^{\rho}$.
    If $H= K_k$ with $k \ge 3$, then $\rho = (k-1)/2$ and $e_H = \binom{k}{2}$. 
    Hence this is equivalent to $k^4 \ll (f/2)^{\frac{k-1}{2}}$, which is true for all~$k$ because $f \gg 1$.
    If $H=K_{s,t}$, then $\rho=st/(s+t-1) \ge s/2$ and $e_H = st$. 
    Hence,~$e_H^2 \ll (f/2)^{\rho}$ is equivalent to $(st)^2 \ll (f/2)^{\frac{st}{s+t-1}}$.
    The hypothesis $\log t = O(s)$, with~$s \le t$, ensures that this is the case, since $(st)^2 = 2^{O(s)}$ and $(f/2)^{s/2} \le (f/2)^{\rho}.$
\end{proof}

\section{Four generators force a linear range of cycle lengths}\label{sec:cycles}

In this section, we prove Theorem~\ref{thm:cycle}.
For an edge $xy$ of $\Gamma_S$, it is convenient to refer to the sum $x+y\in S$ as its \emph{colour}.
As we shall show, a simple construction yields an $8$-cycle in~$\Gamma_S$ whenever $|S|\ge4$.
For $5\le\ell\le n/15$ and $\ell\ne8$, we exploit the invariance of the problem under affine transformations.
Consider $\phi(x)=ux+v$ (with $u\neq 0$) and note that $\phi$ is an affine bijection of $\Z_n$.
We claim that $\Gamma_{S}$ and $\Gamma_{\phi(S)}$ are isomorphic and $\phi'(x)=ux+2^{-1}v$ is an isomorphism between them. 
Indeed, 
if $x+y\in S$ for distinct $x,y$, then $xy$ is an edge in $\Gamma_S$ and
\[
    \phi'(x)+\phi'(y)=(ux+2^{-1}v)+(uy+2^{-1}v)=\phi(x+y)\in \phi(S),
\]
which shows that $\phi'(x)\phi'(y)$ is an edge in $\Gamma_{\phi(S)}$ (and vice versa).
This allows us to assume that~$S$ is of the form $S=\{0,a,b\}$, and hence it suffices to find an $\ell$-cycle in
$\Gamma_{\{0,a,b\}}$.

For the proof of Lemma~\ref{lemma:cycle-on-the-line}, it will be convenient to work in $\Z$ rather than in $\Z_n$ in order to have a total order instead of a cyclic order. 
In particular, if we find a cycle in $\Z$ in some interval of length less than $n$, 
then simply taking all integers modulo $n$ naturally gives rise to a cycle of the same length in $\Z_n$.

The situation for odd and even cycles is slightly different.
With the intention of a concise proof, we treat them simultaneously by considering $\tfrac12\Z$ instead of $\Z$.
The cycles we construct either live in $\Z$ or in $\tfrac12\Z\setminus\Z$ and in the latter case we map $1/2+x$ to $2^{-1}+x \mod n$.
In both cases, a short enough interval in $\Z$ or $\tfrac12\Z\setminus\Z$ maps to an interval in $\Z_n$ of the same length
and cycles in such intervals are mapped to cycles of the same length.
\begin{lemma}\label{lemma:cycle-on-the-line}
    Let $a,b$ be positive integers with $2a\le b$. 
    For every integer $\ell\ge5$ with $\ell\ne8$, the sum graph on $\tfrac12\mathbb Z$
    with colours $\{0,a,b\}$ contains an $\ell$-cycle whose vertices lie in an interval of length at most $a\ell+4b$.
\end{lemma}
\begin{proof}
    We assume first that $b > 2a$. 
    Write $\ell=4m+4+r$ with $m\ge0$ and $r\in\{1,2,3,8\}$. 
    The idea is to build an $\ell$-cycle by first constructing two vertex-disjoint paths of length $2m+1$ with the same colour sequence and then joining their endpoints by paths of lengths 2 and $r$. 

    Let $d_1, \ldots, d_m \in \{a,b\}$ be unspecified for now. 
    Set $t_0=0$ and $t_i=d_1+\cdots+d_i$ for $i \in [m]$.
    Define
    \begin{align*}
        W\coloneqq 0,d_1,0,d_2,\dots,0,d_m,0
    \end{align*}
    to be a sequence of colours. 
    For $x \in \frac{1}{2}\mathbb{Z}$ with $x>0$, let $P_x$ denote the path starting at $x$ with colour sequence $W$. 
    Observe that the endpoints of this path are $x$ and $-x-t_m$. 
    Indeed, a path starting at a vertex $v >0$ and taking edges of colours 0 and $d_i$ has vertices $v$, $-v$ and $v+ d_i$.
    Thus, the first $2m$ edges of $P_x$ take $x$ to $x+t_m$, and the final edge takes it to $-x-t_m$.
    
    Set $y=x+b-a$ and let $J$ be the cherry joining $-x-t_m$ to $-y-t_m$ with colour sequence~$b,a$:
    \begin{align}\label{eq:cherryba}
        -x-t_m \,\, \xlongrightarrow{b} \,\, x+t_m+b \,\, \xlongrightarrow{a} \,\, a-b-x-t_m \,\, = \,\, -y - t_m.
    \end{align}
    As we can see, following $P_x$, then $J$, and finally $P_y$ in reverse gives a walk from $x$ to $y$ of length~$4m+4$. 
    To close this walk, we take a path $Q_r$ of length $r$ from $y$ to $x$. 
    Now we choose~$x$ and hence $y$ (in terms of $a,b$).
    The table gives the choice of $x$ and the colour sequence of $Q_r$ in each case:
    \begin{center}
\begin{tabular}{cccl}
\hline
\noalign{\vskip 2pt}
$r$ & $\ell$ & $x$ & Colour sequence of $Q_r$ \\
\noalign{\vskip 2pt}
\hline
\noalign{\vskip 3pt}
$1$ & $4m+5$  & $a/2$     & $b$               \\[2pt]
$2$ & $4m+6$  & $(a+b)/2$ & $b,a$             \\[2pt]
$3$ & $4m+7$  & $(a+b)/2$ & $b,0,b$           \\[2pt]
$8$ & $4m+12$ & $a+b$     & $a,0,b,a,b,a,0,b$ \\[2pt]
\hline
\end{tabular}
\end{center}

We now verify that $Q_r$ ends at $x$, giving a closed walk of length $\ell$.
Indeed, for $r=1$, the edge of colour $b$ joins $y$ to $x$, since $x+y=b$. For $r\in\{2,3\}$, the corresponding colour sequences give
the following paths:
\begin{align}
r=2:\quad
& y=\frac{3b-a}{2}
  \xlongrightarrow{b} \frac{a-b}{2}
  \xlongrightarrow{a} \frac{a+b}{2}=x,
\label{eq:closingpathr2}\\[6pt]
r=3:\quad
& y=\frac{3b-a}{2}
  \xlongrightarrow{b} \frac{a-b}{2}
  \xlongrightarrow{0} \frac{b-a}{2}
  \xlongrightarrow{b} \frac{a+b}{2}=x.
\label{eq:closingpathr3}
\end{align}
For $r=8$, we have $y=2b$ and $x=a+b$, and the sequence gives
\begin{align}\label{eq:closingpathr8}
    y= 2b \,\xlongrightarrow{a}\, a-2b \,\xlongrightarrow{0}\, 2b-a
       \,\xlongrightarrow{b}\, a-b \,\xlongrightarrow{a}\, b \,\xlongrightarrow{b}\, 0
       \,\xlongrightarrow{a}\, a \,\xlongrightarrow{0}\, -a \,\xlongrightarrow{b}\, a+b = x.
\end{align}
Since $b>2a$, the nine displayed vertices are distinct, so $Q_8$ is a path.
It remains to check that the four paths meet only at their prescribed endpoints.

By~\eqref{eq:cherryba}, the internal vertex of $J$ is $y+t_m+a$, which exceeds both $\max V(P_x\cup P_y)=y+t_m$ and~$\max V(Q_r)=y$.
Hence, the internal vertex of $J$ avoids $P_x\cup P_y \cup Q_r$. 
Now, let~$T \coloneqq \{0,t_1,\ldots,t_m\}$.
As
\begin{align}\label{eq:vertexsetPxPy}
V(P_x) = \big \{\pm(x+t):t\in T \big \}
\qquad\text{and}\qquad
V(P_y) = \big \{\pm(x+b-a+t):t\in T \big \},
\end{align}
every internal vertex of $Q_r$ avoids $P_x\cup P_y$ for $r \in \{1,2,3\}$.
Indeed, $Q_1$ has no internal vertices, and by~\eqref{eq:closingpathr2} and~\eqref{eq:closingpathr3} every internal vertex of $Q_2$ or $Q_3$ has absolute value~$(b-a)/2<x=(a+b)/2$, whereas all vertices of $P_x$ and $P_y$ have absolute value at least $x$.
For $r=8$, the only internal vertices of $Q_r$ outside the interval $(-x,x)$ are $\pm(2b-a)$. 
Since $2b-a<y$, they both avoid $P_y$. 
Moreover, since $2b-a=x+(b-2a)$, they avoid $P_x$ precisely when $b-2a\notin T$.
The vertex sets in~\eqref{eq:vertexsetPxPy} are disjoint precisely when no two elements of $T$ differ by $b-a$. 
It therefore suffices to choose the $d_i$'s so that this holds and, when $r=8$, also $b-2a\notin T$.

We choose the $d_i$'s so that both previous conditions are satisfied. 
Set
$k=\lceil (b-a)/a\rceil$ and
\begin{align*}
    d_i=
    \begin{cases}
        b, & \text{if } k\mid i+1,\\
        a, & \text{otherwise}.
    \end{cases}
\end{align*}
In words, we put $b$ in positions $k-1,2k-1,3k-1,\ldots$ and $a$ everywhere else. 
For $i<j$, the partial sum $t_j-t_i$ is at least $b$ if it contains at least one $b$, and at most $(k-1)a$ otherwise. 
Since~$(k-1)a<b-a<b$, it follows that no two elements of $T$ differ by $b-a$.
To see why~$b-2a\notin T$, observe that every partial sum $t_i$ before the first $b$ is at most $(k-2)a<b-2a$, whereas every partial sum $t_i$ containing at least one $b$ is at least $b>b-2a$. 
The choice of the~$d_i$'s therefore gives both required properties.

It remains to show that the vertices of our $\ell$-cycle lie in an interval of length at most $a\ell +4b$.
Exactly
$\lfloor(m+1)/k\rfloor$ of the $d_i$'s equal $b$, so
\begin{align*}
    t_m=am+(b-a)\left\lfloor\frac{m+1}{k}\right\rfloor
       \le am+a(m+1)=2am+a.
\end{align*}
By~\eqref{eq:closingpathr2},~\eqref{eq:closingpathr3},~\eqref{eq:closingpathr8} and~\eqref{eq:vertexsetPxPy}, every vertex other than the centre of $J$ has absolute value at most~$y+t_m$. 
Since the centre of $J$ is $x+t_m+b$ and $x \le a+b$, it follows that the cycle lies in an interval of length at most
\begin{align*}
    2(x+t_m+b)\le 2(2am+a) + 2(a+2b)\le 4am+4a+4b\le a\ell+4b.
\end{align*}
In the last inequality, we used that $\ell\ge4m+5$.

Finally, suppose that $b=2a$. The map $v\mapsto v-a/2$ is an isomorphism from the sum graph on $\tfrac12\mathbb Z$ with colours $\{0,a,2a\}$ to the sum graph on the same vertex set with colours $\{-a,0,a\}$, since $(u-a/2)+(v-a/2)=u+v-a$. 
We construct the cycle in the latter graph.

Let $h=\lfloor\ell/2\rfloor$ and set $v_j=(-1)^{j-1}ja$ for $j \in [h]$. Since
$v_j+v_{j+1}=(-1)^ja$ for $j<h$, the sequence
\begin{align*}
    v_1,\ldots,v_h,-v_h,\ldots,-v_1,v_1
\end{align*}
forms a cycle of length $2h$. 
Indeed, the edges joining $v_h$ to $-v_h$ and $-v_1$ to $v_1$ have colour $0$, and the $2h$ vertices $\pm v_1,\ldots,\pm v_h$ are all distinct. 
If $\ell$ is odd, replace the edge from $-v_1=-a$ to $v_1=a$ by the path $-a,0,a$. 
This gives a cycle of length $2h+1$, since $0$ is a new vertex. 
In either case, the vertices lie in $[-ha,ha]$, an interval of length $2ha\le a\ell$.
\end{proof}

We are now ready to prove Theorem~\ref{thm:cycle}.

\begin{proof}[Proof of Theorem~\ref{thm:cycle}]
    Suppose first that $5\le\ell\le n/15$ and $\ell\ne8$.
    By Lemma~\ref{lemma:cycle-on-the-line} and the discussion preceding it, it suffices to find an affine image $\{0,a,b\}$ of $S$ with $2a\le b$ and~$a\ell+4b<n$.
    Choose distinct colours $s_0,s_1\in S$. Since $n$ is prime, $s_1-s_0$ is invertible in $\mathbb Z_n$, so the affine map~$s\mapsto (s-s_0)/(s_1-s_0)$ sends $s_0$ to $0$ and $s_1$ to $1$.
    We may therefore assume that~$S=\{0,1,t\}$.
    Let $k\ge2$ be an integer to be chosen later.
    We observe that for $n>k$ there is an integer~$q$ with $1\le |q|\le k-1$ such that $qt$ has an integer representative in $[1,n/k]$.
    Indeed, the residues~$0,t,\ldots,(k-1)t$ are distinct, and the $k$ gaps between them in cyclic order sum to~$n$.
    Thus some gap, say from $it$ to $jt$, has length at most $n/k$, and hence we can take $q=j-i$.

    We now multiply the colours by $q$, obtaining $qS=\{0,q,qt\}$.
    Let $d$ be the length of the chosen gap, so $1\le d\le n/k$ and $d\equiv qt\pmod n$. 
    Write the three integer representatives~$0,q,d$ in increasing order as $x<y<z$.
    Let $a=\min\{y-x,z-y\}$ and $b=z-x$. Then~$b=(y-x)+(z-y)\ge 2a$.
    Since affine changes of the colours preserve the graph up to isomorphism, we may choose either endpoint as the new origin.
    If $a=y-x$, the map $w\mapsto w-x$ sends the three colours to $\{0,a,b\}$.
    If $a=z-y$, the map $w\mapsto z-w$ gives the same set.

    Since $a$ is the minimum distance between two representatives, we have $a\le |q| \le k-1$.
    Additionally, $b=(y-x)+(z-y)\le |q|+d\le k-1+n/k$. Recall that, by Lemma~\ref{lemma:cycle-on-the-line}, it suffices to show that $a\ell+4b<n$.
    For any $c>0$ and $\ell\le cn$, we have
    \begin{align*}
        a\ell+4b \le (k-1)cn+4(k-1+n/k)
        = \left((k-1)c+\frac4k\right)n+4(k-1).
    \end{align*}
    For fixed $k$ and $c$, this bound is less than $n$ for all sufficiently large $n$ provided
    \begin{align*}
        (k-1)c+\frac4k<1
        \quad\Longleftrightarrow\quad
        c<\frac{1-4/k}{k-1}=\frac{k-4}{k(k-1)}.
    \end{align*}
    For integers $k\ge2$, the quantity $(k-4)/(k(k-1))$ is maximised at $k=7$ and $k=8$, where it equals $1/14$. 
    Taking $k=7$ and $c=1/15$ therefore gives the claimed range $\ell\le n/15$.

    For $\ell=8$, let $T=\{a_1,a_2,a_3,a_4\}$ be a 4-set.
    Observe that at most one partition of the four colours into two pairs has equal pair sums.
    Indeed, if two pairings had equal sums, we could relabel so that $a_1+a_2 \equiv a_3+a_4 \pmod n$ and $a_1+a_3 \equiv a_2+a_4 \pmod n$. 
    Subtracting gives~$2(a_2-a_3) \equiv 0 \pmod n$, which is a contradiction.
    If such a partition exists, order the colours so that its pairs are $\{a_1,a_3\}$ and $\{a_2,a_4\}$. 
    Otherwise, order the colours arbitrarily.
    With indices modulo 4, we claim that the four sums $b_i\coloneqq a_i+a_{i+1}$ are distinct.
    Indeed,~$b_i-b_{i+1} \equiv a_i-a_{i+2}\not \equiv 0$ for every $i$, so $b_i$ differs from both its neighbours. 
    Moreover, our ordering gives~$b_i \equiv a_i+a_{i+1}\not \equiv a_{i+2}+a_{i+3} \equiv b_{i+2} \pmod n$.
    Hence, the four sums are pairwise distinct.
    Now, choose $x\in\Z_n$ so that $2x\not \equiv a_i+b_j \pmod n$ for all $i,j$, which excludes at most $16$ values of $x$.
    The eight vertices $x-a_i$ and $b_i-x$ are distinct. 
    Joining $x-a_i$ to $b_i-x$ and then $b_i-x$ to $x-a_{i+1}$ gives edges of colours $a_{i+1}$ and $a_i$, respectively, and hence an $8$-cycle.
\end{proof}

\section{AI Statement}

In the early stages of this project, we used Freiman's lemma and the machinery developed by Green~\cite{Green2005CountingSets} to bound the number of $k$-sets in $\Z_n$ whose restricted sumset has size at most $m$.
Combined with the first moment method, this bound yielded the $0$-statement of Theorem~\ref{thm:clique}.
For fixed $k$, we also established the $1$-statement by showing, via a second moment argument, that $\Gamma_p$ contains a rainbow copy of $K_k$ with high probability whenever $p\gg n^{-2/(k-1)}$.

We then shared our proof with a generative AI assistant, which proposed an alternative argument combining Freiman's lemma with linear-algebraic tools, including the Smith normal form.
We subsequently realised that the argument could be carried out using only elementary linear algebra, without invoking either Freiman's lemma or the Smith normal form.
The deterministic result on cycles was also obtained by a generative AI assistant after several rounds of interaction with the authors.

\section*{Acknowledgments}

Letícia Mattos was partially supported by the Alexander von Humboldt Foundation and Felix Joos was partially supported by the Deutsche Forschungsgemeinschaft (DFG, German Research Foundation) -- 428212407.

\bibliographystyle{bib-style}
\bibliography{references}

\end{document}